\documentclass[12pt]{amsart}
\usepackage[utf8]{inputenc}
\usepackage{style} 
\usepackage{float}
\usepackage{amsfonts}
\usepackage{comment}

\makeatletter
\def\namedlabel#1#2{\begingroup
 #2%
 \def\@currentlabel{#2}%
 \phantomsection\label{#1}\endgroup
}
\makeatother

\title[Translations in p-Colored Carpets]{Translations in q-Colored Carpets}
\author[C. Adams]{Colin Adams}
\address{Department of Mathematics, Williams College, Williamstown, MA 01267}
\email{cadams@williams.edu}

\author[M. Keyes]{Michael Keyes}
\address{Department of Mathematics, Williams College, Williamstown, MA 01267}
\email{mak5@williams.edu}

\begin{document}

\begin{abstract}
   This paper provides an introduction to $q$-colorings of carpets followed by a proof that a $q$-colored carpet admits an oblique translation if and only if the carpet is periodic and admits a diagonal translation. Further, if a $q$-colored carpet admits a horizontal or vertical translation, then a finite number of rows or columns can be removed to obtain a carpet with a diagonal translation. 
\end{abstract}

\maketitle
\section{introduction}

In \cite{ciprazorn}, Barry Cipra and Paul Zorn introduced the idea of tri-coloring a carpet and presented some of the beautiful patterns that result. Here we consider the more general $q$-colored carpets, obtained by applying Fox $q$-coloring \cite{Fox2} from knot theory to carpets. 

\begin{figure}[htpb]
    \centering
    \includegraphics[width=0.5\linewidth]{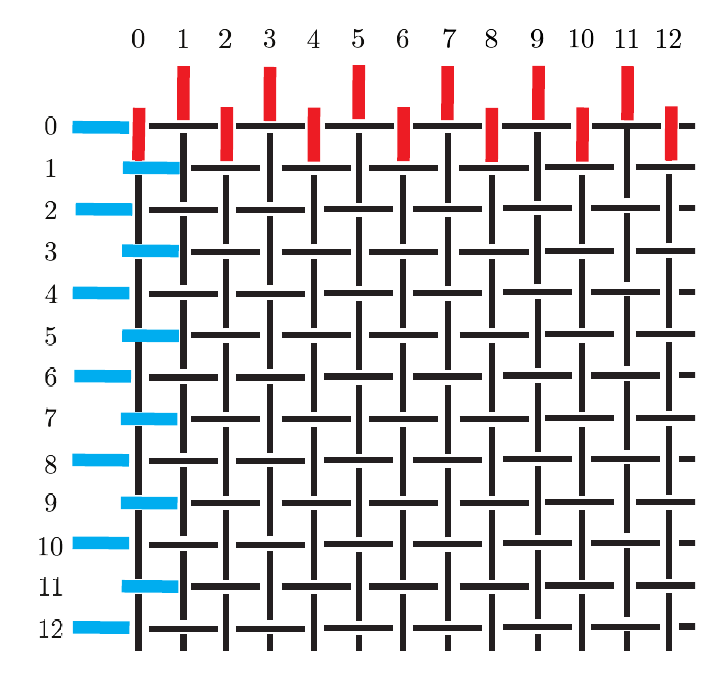}
    \caption{The first dozen horizontal and vertical strings of a carpet, with string index labels. The top fringe is shown in red with thickened strands and the left fringe is shown in light blue with thickened strands.}
    \label{fig:carpet}
\end{figure}

By a carpet, we mean an alternating weave over the fourth quadrant of the plane with a countable number of vertical strands and a countable number of horizontal strands, as in Figure \ref{fig:carpet}. 

For a given positive integer $q$, we can choose elements of $\mathbb{Z}_q$ to color the strands of the fringe. Then, at each crossing we have the rule that for the three labels meeting there, where $z$ is the label of the overstrand and $x$ and $y$ are the labels for the understrands, $x +y \equiv 2z \pmod q$. The choice of colors on the fringe then determines the colors on the rest of the strands in the carpet.  For carpet $X$, the color of the overstrand in position $(i, j)$, where $i$ specifies the row and $j$ specifies the column is denoted by $X(i,j)$. In figures, we widen each strand into a ribbon that then, once labelled, yields a colored square for each overstrand. All figures will only show a truncation of the entire carpet corresponding to the upper left corner of the carpet. 

See \cite{coloringcarpetsbook} for much more on $q$-colored carpets. There, certain types of carpets were defined. Let $\mathbb{V}_q$ denote the collection of all $q$-colored carpets for a given positive integer $q$. It is a vector space when $q$ is prime and a $\mathbb{Z}_q$-module otherwise. 

\begin{figure}[htbp]
    \centering
\includegraphics[width=.7\linewidth]{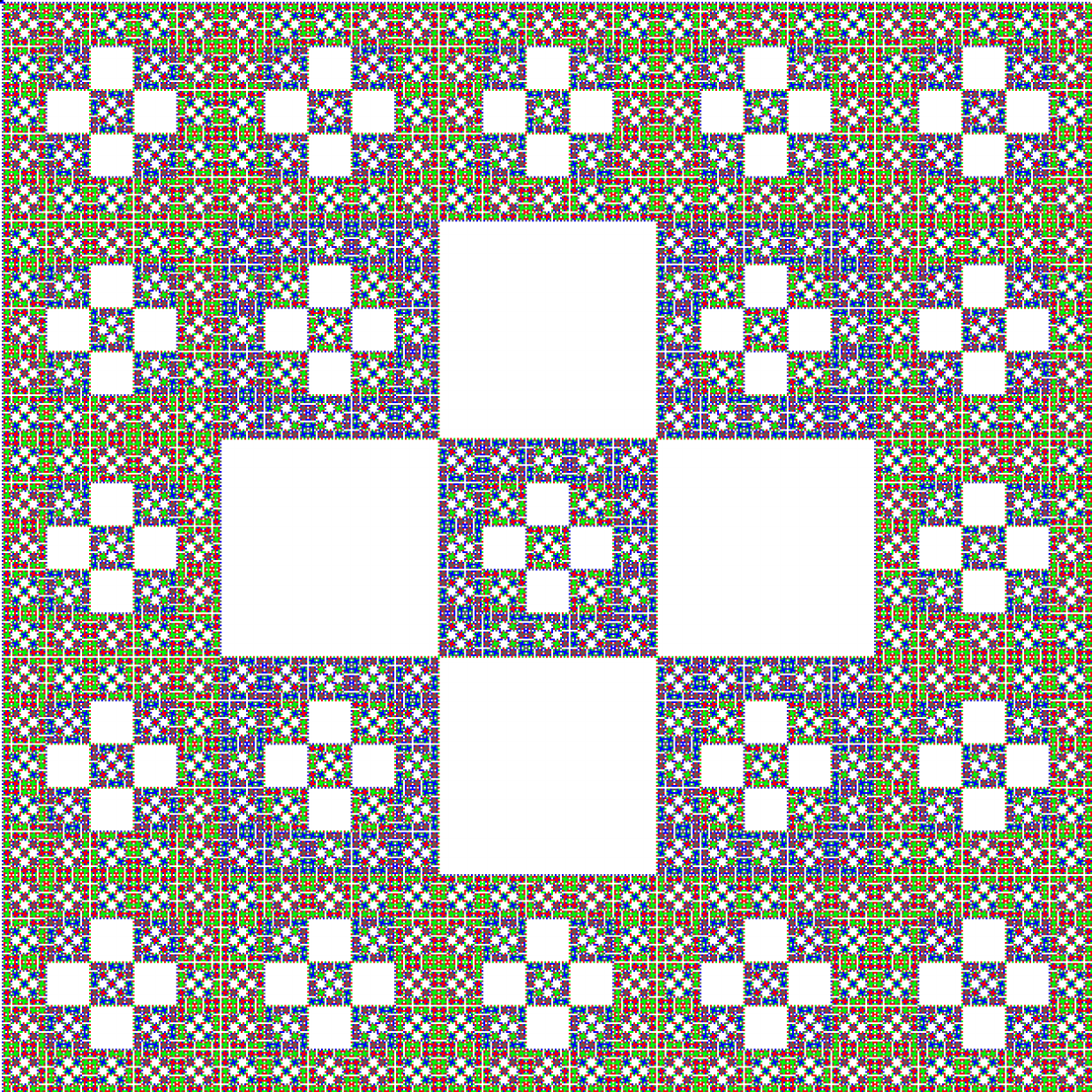}
    \caption{A terminating carpet for $q = 5$ with just the first entry in each fringe non-zero.}
    \label{fig:difference5}
\end{figure}

A {\bf terminating carpet} is a carpet such that only a finite number of fringe strand labels are non-zero. An example for $q = 5$, where the first strand in each fringe is labelled with a 1 and all the rest of the fringes are labelled with 0  appears in Figure \ref{fig:difference5}. We denote the collection of all terminating $q$-colored carpets by $\mathbb{T}_q$. 

\begin{figure}[htbp]
    \centering
    \begin{subfigure}[b]{0.48\textwidth}
        \centering
        \includegraphics[width=\textwidth]{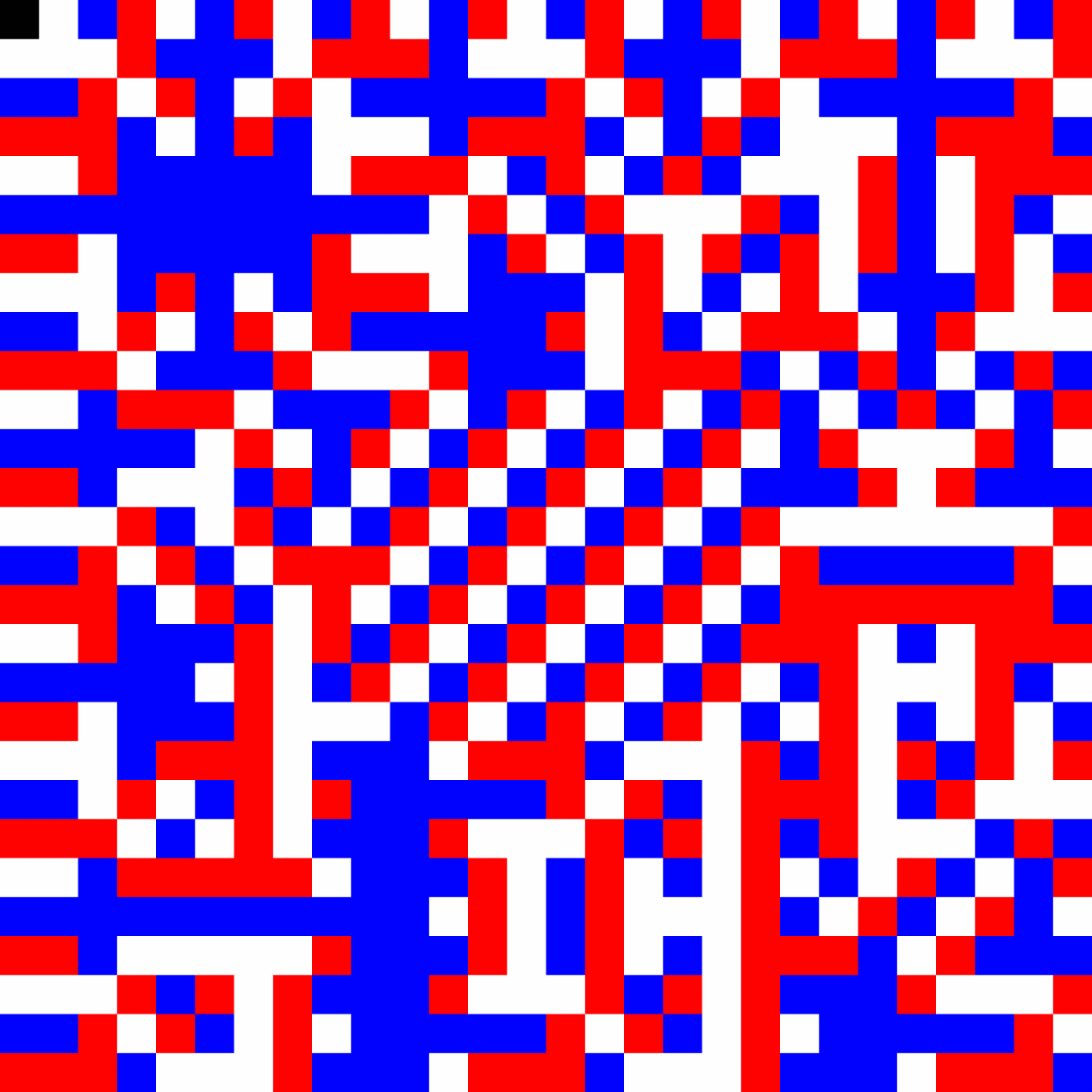}
        \label{fig:sub1}
    \end{subfigure}
    \hfill
    \begin{subfigure}[b]{0.48\textwidth}
        \centering
        \includegraphics[width=\textwidth]{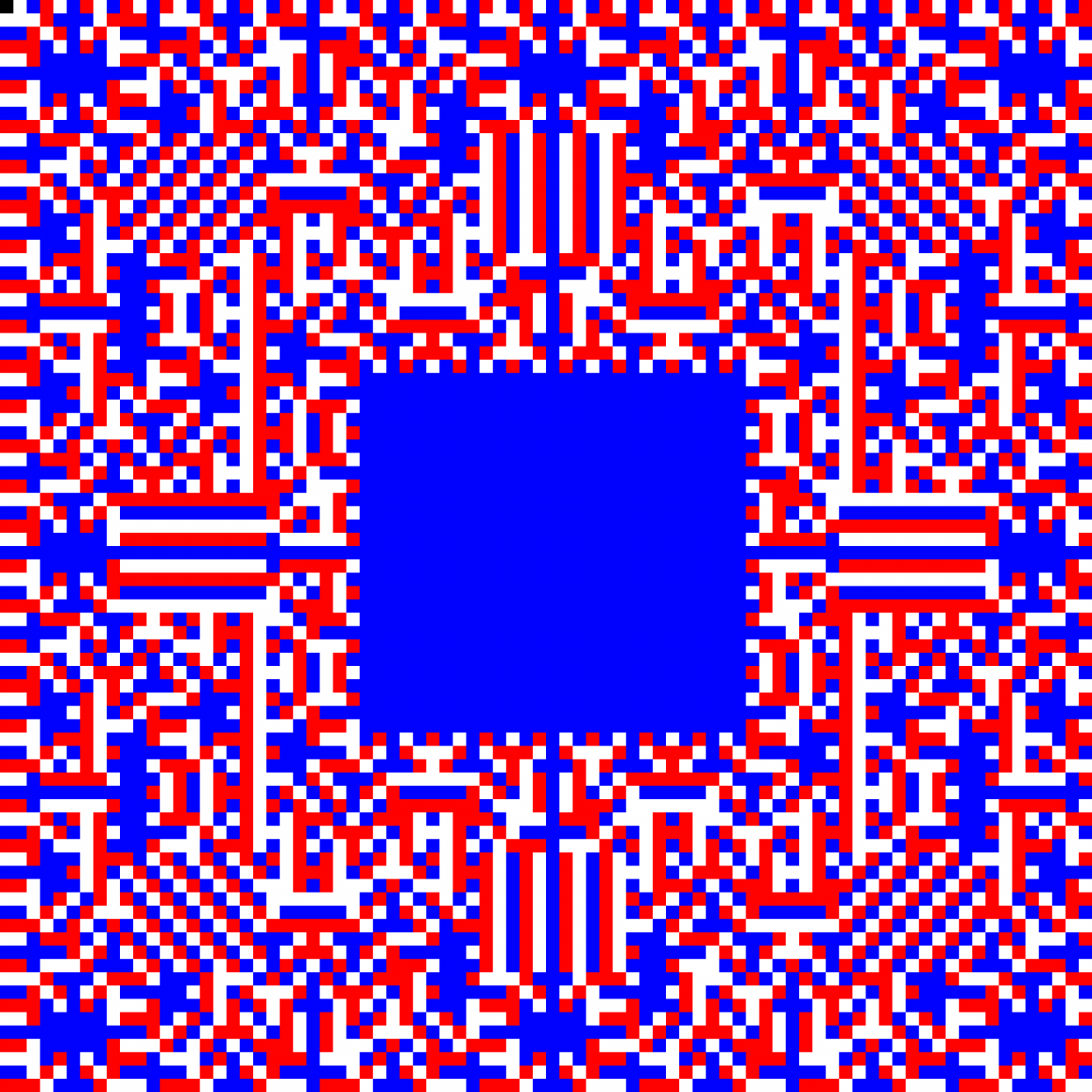}
        \label{fig:sub2}
    \end{subfigure}
    
    
    \begin{subfigure}[b]{0.48\textwidth}
        \centering
        \includegraphics[width=\textwidth]{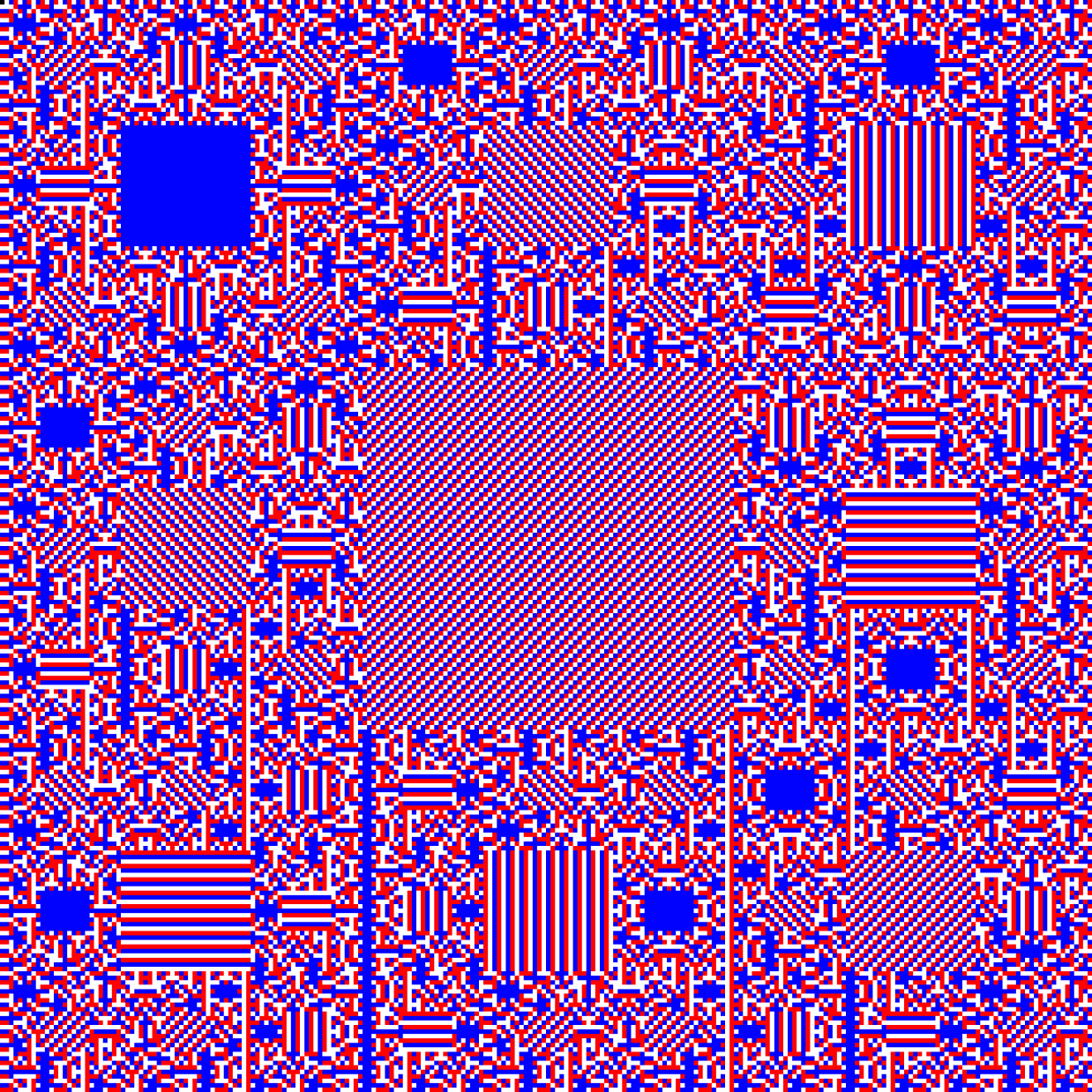}
        \label{fig:sub3}
    \end{subfigure}
    \hfill
    \begin{subfigure}[b]{0.48\textwidth}
        \centering
        \includegraphics[width=\textwidth]{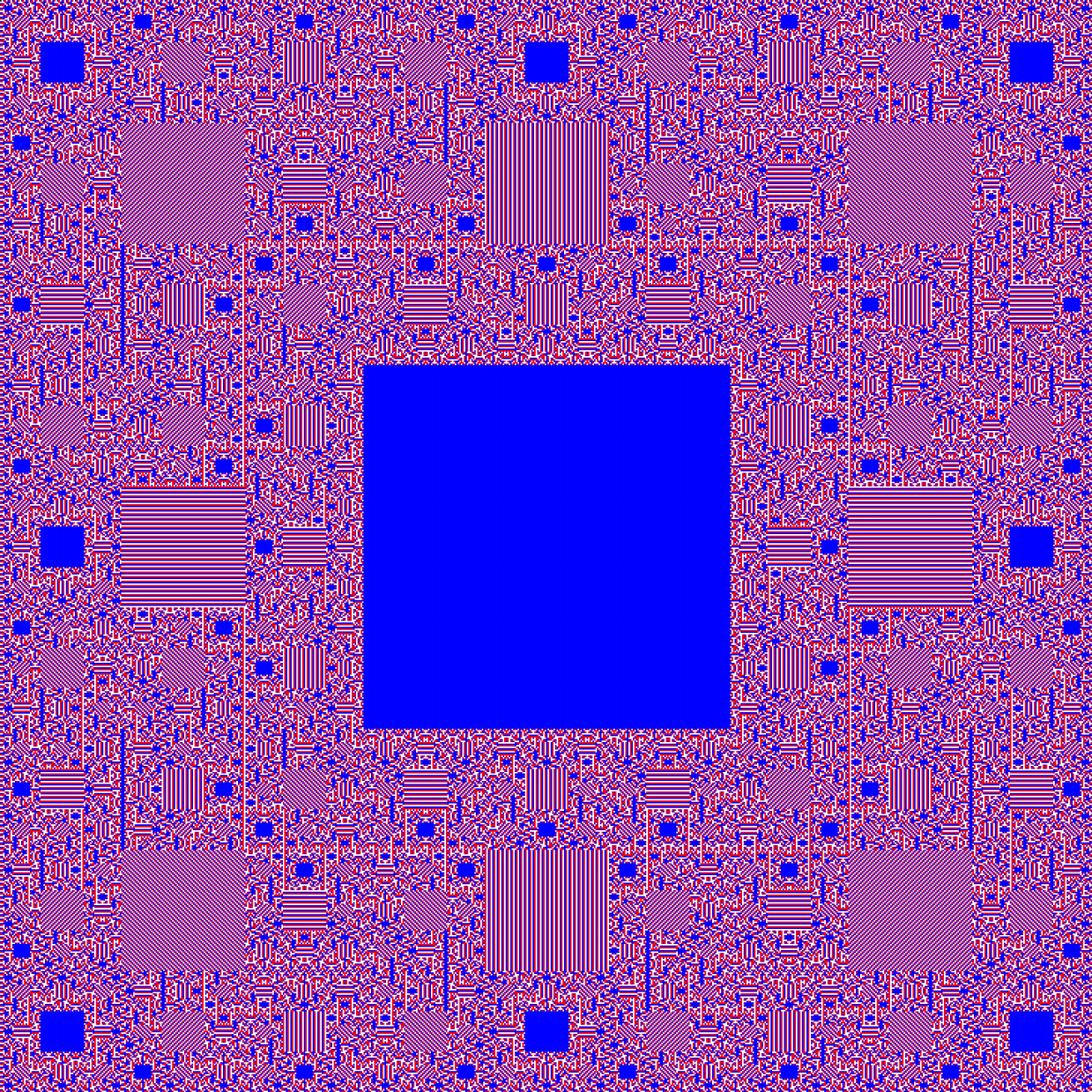}
        \label{fig:sub4}
    \end{subfigure}
 
    \caption{A 3-colored carpet with periodic fringe showing scales 27 x 27, 81 x 81, 243 x 243 and 729 x 729.}
    \label{fig:main}
\end{figure}

A {\bf periodic carpet} is a carpet such that both the left and top fringe labels appear in periodic patterns. We denote the periodic $q$-colored carpets by $\mathbb{P}_q$. An example for $q =3$ at various scales, a version of which which first appeared in \cite{ciprazorn}, is shown in Figure \ref{fig:main}. The resulting carpets yield fascinating patterns. 

A {\bf rational carpet} is a carpet such that both fringes are eventually periodic.  These are denoted $\mathbb{Q}_q$. Note that $\mathbb{T}_q \subset \mathbb{Q}_q$ and $\mathbb{P}_q \subset \mathbb{Q}_q$.      An {\bf irrational carpet} is a carpet such that at least one of the fringes is not eventually periodic, and that collection is denoted $\mathbb{I}_q$. A {\bf properly irrational carpet} is a carpet such that neither fringe is eventually periodic.

We will say that for $q$-colored carpets $X$ and $Y$, $X \subset Y$ if $X$ sits inside $Y$. 

In Chapter 7 of \cite{coloringcarpetsbook}, the idea of a translation of a carpet was defined. We say carpet $X$ has a {\bf translation} if $X(i,j) = X(i + a, j+b)$ for all non-negative integers $i,j \geq 0$ and for fixed nonnegative integers $a$ and $b$ such that $a + b$ is even and at least one of them is nonzero. We restrict to $a + b$ even so that vertical strands are sent to vertical strands. When there is a translation, we see a shifted copy of the original carpet contained within itself. An {\bf oblique translation} is a translation such that both $a$ and $b$ are positive. Note that when there is a translation of $X$, we have $X \subset X$.

In \cite{coloringcarpetsbook}, the question was asked as to exactly which carpets admit a translation. There, it was proved that terminating carpets do not admit a translation.  In this paper, we prove that a carpet admits an oblique translation if and only if it is a periodic carpet with a diagonal translation, which is to say  $X(i,j)=X(i+c,j+c)$, for all $i,j$ and some fixed $c\in \mathbb{N}$. In fact, such a carpet will also always have a vertical and a horizontal translation.

\begin{figure}[htbp]
\begin{subfigure}[h]{0.45\linewidth}
\includegraphics[width=\linewidth]{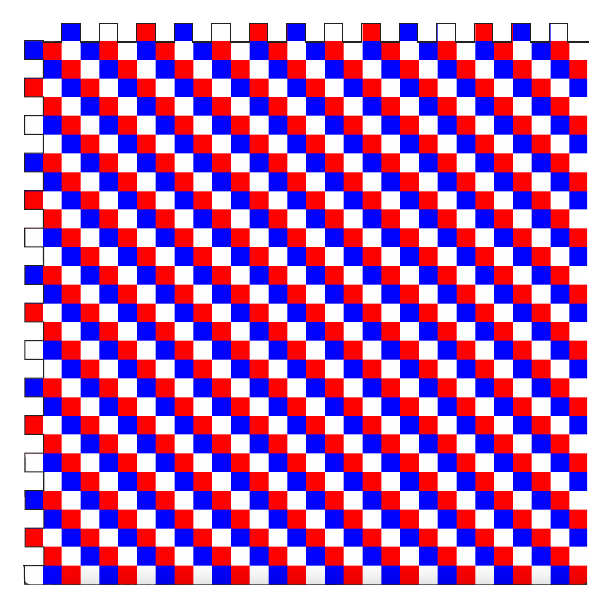}
\caption{}
\end{subfigure}
\hfill
\begin{subfigure}[h]{0.45\linewidth}
\includegraphics[width=\linewidth]{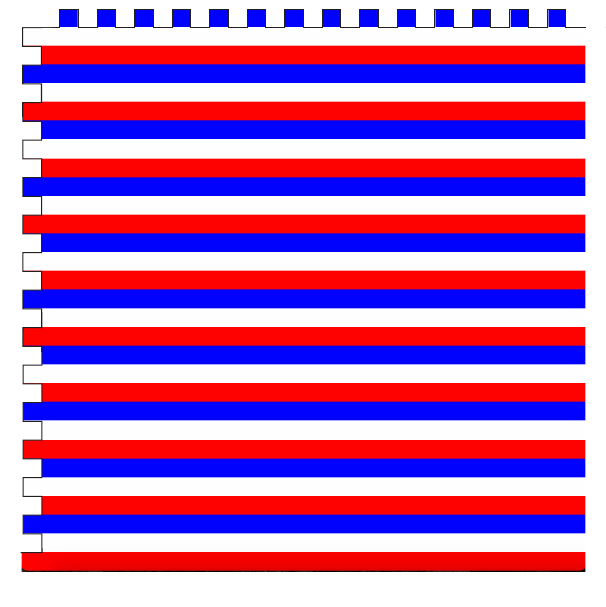}
\caption{}
\end{subfigure}%
\caption{Examples of 3-colored carpets that admit translations.}
\label{fig:3translational}
\end{figure}

\begin{figure}[htpb]
    \centering
    \includegraphics[width=0.8\linewidth]{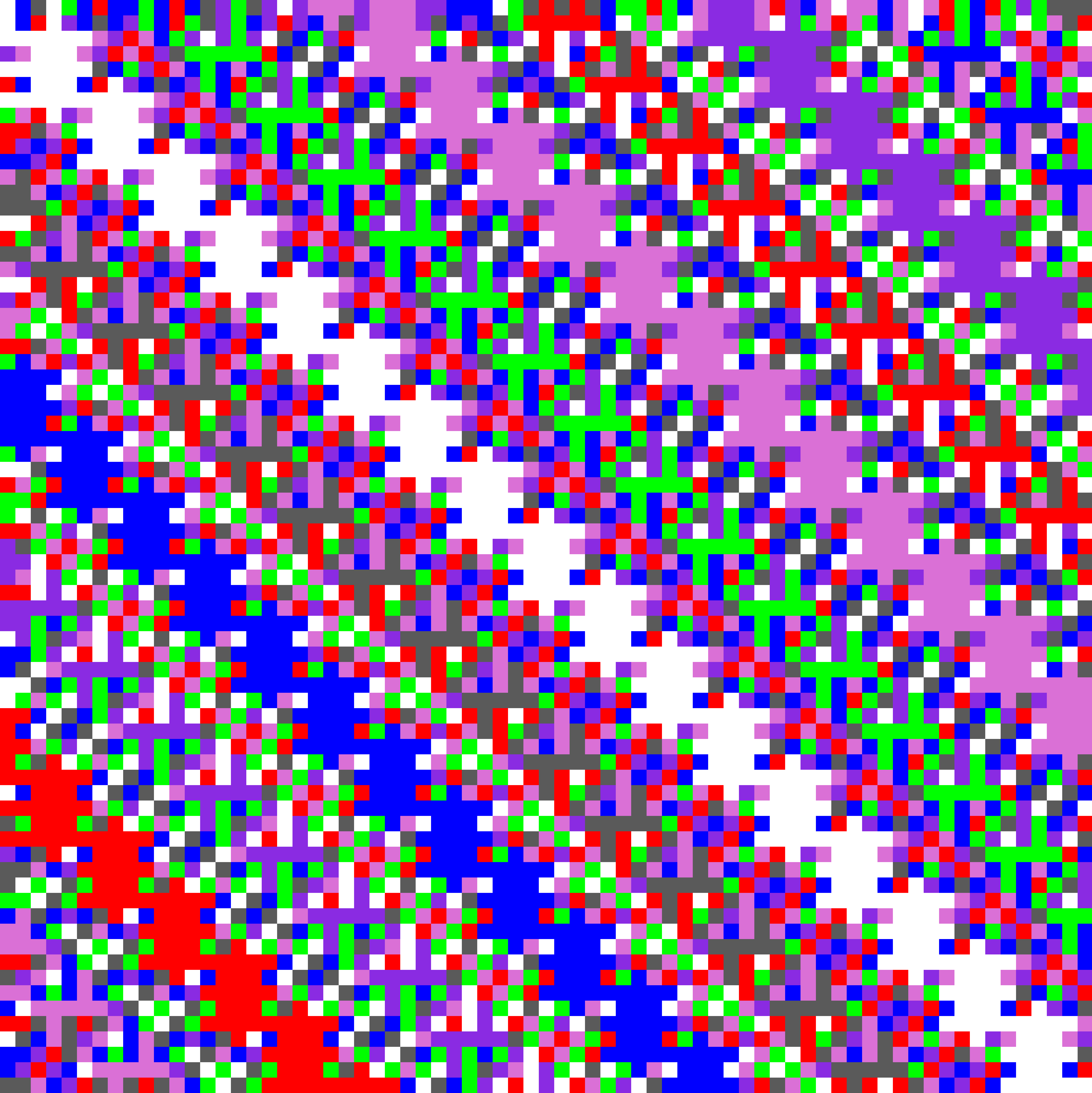}
    \caption{An example of a 7-colored carpet that has translations.}
    \label{fig:7translational}
\end{figure}

In Figures \ref{fig:3translational} and \ref{fig:7translational}, we see some examples of periodic carpets that do possess oblique translations. Note that in addition to the diagonal translation, such carpets can have many other translations as in Figure \ref{fig:3translational}. 
Note also that there are many periodic carpets that do not admit a diagonal translation and therefore do not admit any oblique translation, as exemplified by the carpet depicted in Figure \ref{fig:main}.

\begin{figure}[htbp]
    \centering
    \includegraphics[width=.8\linewidth]{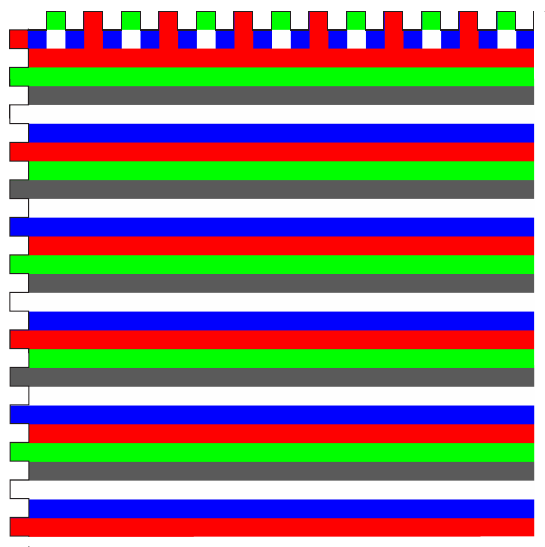}
    \caption{A 5-colored carpet with a horizontal translation of length 4, but no diagonal or vertical translation, unless the top two rows are removed.}
    \label{fig:horizontalbutnotdiagonal}
\end{figure}

 One can also ask about carpets that admit either horizontal or vertical translations. In 
 Figure \ref{fig:horizontalbutnotdiagonal}, we see a 5-colored carpet that has a horizontal translation of length 4 but no vertical or diagonal translation. So the translation being oblique is necessary.

In Section 2, we prove that if a carpet has an oblique translation, then it is a periodic carpet. 
In Section 3, we show that a periodic carpet has periodic rows and columns.  Note that Theorem 7.9 of \cite{coloringcarpetsbook} proved that the rows and columns of any rational carpet are all eventually periodic. So, this is an improvement of that result when we restrict to periodic carpets. 

In Section 4, we use the previous result to  prove $X$ has an oblique translation if and only if $X$ has a translation on the main diagonal i.e. $X(i,j)=X(i+c,j+c)$ for all $i,j$. Note that in the process of proving that, we also show such an $X$ has both a horizontal and a vertical translation. 

In Section 5, we consider carpets that do have just a horizontal or vertical translation. We show that a carpet $X$ that possesses a horizontal (or vertical) translation contains a carpet $Y$ obtained by removing a finite number of rows (or columns)  from the top (or left) of $X$  such that $Y$ admits horizontal, vertical and diagonal translations. We see this phenomenon in Figure \ref{fig:horizontalbutnotdiagonal}, where we could remove the top two rows from the carpet to obtain a carpet with horizontal, vertical and diagonal translations.

\section{Proof of Periodicity}

First, we need to show that a carpet with  an oblique translation is determined by a specified finite number of strands. We first consider an $a \times b$ rectangle in a carpet.

\begin{lemma}\label{rectangledetermined} Let integers $a,b > 0$. An $a\times b$ rectangle in a $q$-colored carpet is determined by the vertical strands in two rows, and the horizontal strands in two columns. The pair of rows are the row above the rectangle and the first row of the rectangle, or the row below the rectangle and the last row of the rectangle. The pair of columns are the column to the left of the rectangle and the first column in the rectangle or the column to the right of the rectangle and the last column in the rectangle. 
\end{lemma}

\begin{figure}[htpb]
    \centering
    \includegraphics[width=0.7\linewidth]{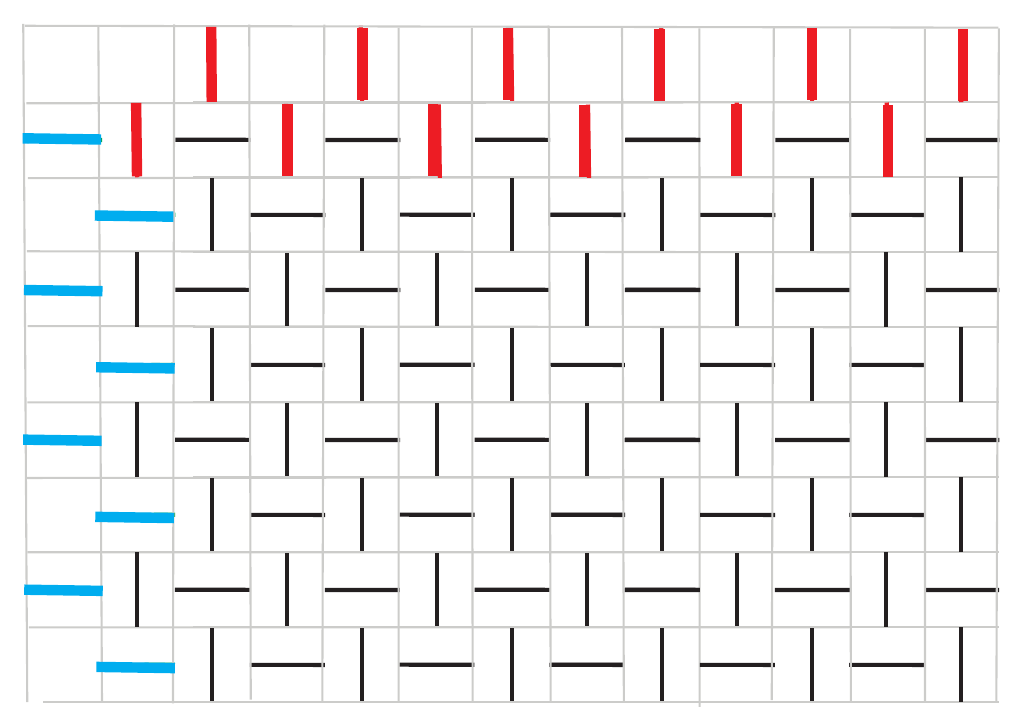}
    \caption{A rectangle is determined by the thickened red and blue labels.}
    \label{fig:rectangledetermined}
\end{figure}

\begin{proof} See Figure \ref{fig:rectangledetermined}. The thickened red and light blue strands can easily be seen to determine the rest of the rectangle using the crossing rule. Then, rotating the picture repeatedly by $90^\circ$ yields the other cases.
\end{proof}

\begin{lemma}\label{translationfinitedetermines}
    If $X$ has a translation $X(i,j)=X(i+a,j+b)$, with $a,b > 0$, then the fringe strands $X(0,2s_1)$, $X(2r_1,-1)$ where $2s_1<a,2r_1<b$, and  $X(-1,2s_2+1)$, $X(2r_2+1,-1)$ where $2s_2+1<a,2r_2+1<b$ determine the entire carpet. 
\end{lemma}

Note that the strands listed in the statement of the lemma are exactly the thickened colored strands depicted in Figure \ref{fig:rectangledetermined}. 

\begin{proof}
    We prove this theorem by showing that for each positive integer $n$, every strand that has coordinates $(i,j)$ with $i< na, j< nb$ is determined uniquely after applying the translation $n-1$ times. In other words, the $na \times nb$ rectangle in the upper left corner of the carpet is determined. 
    We will be using induction on $n$ to show this. 

    We begin with the base case of $n=1$. Utilizing Lemma \ref{rectangledetermined},  we determine every strand that has coordinates $(i,j)$ with $i< a, j< b$.

    Now, assume we have proved the theorem for $n-1$ and we need to show it for $n$. To show that the $(n+1)a \times (n+1)b$ rectangle in the upper left corner of the carpet $X$ is determined, we partition it into four sub-rectangles, as in Figure \ref{fig:transdeterminingvisual}. 
    
    \begin{figure}[htpb]
    \centering
    \includegraphics[width=0.7\linewidth]{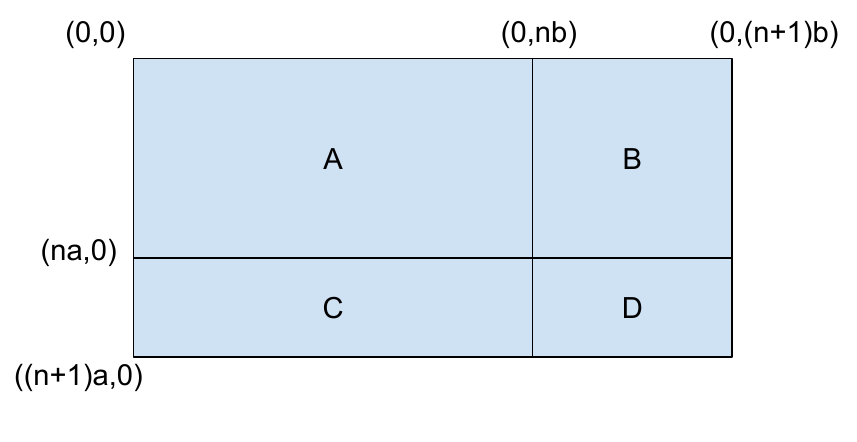}
    \caption{Partitioning an $(n+1)a \times (n+1)b$ rectangle into four sub-rectangles.}
    \label{fig:transdeterminingvisual}
\end{figure}
    
    The rectangle $A$ is the $na \times nb$ rectangle that has been obtained from the induction hypothesis. Using the translation, we have that $D$ is then a subsection of $X$ that is already determined. Thus, it remains to determine rectangles $B$ and $C$. Due to the similarity between the cases we will only show this for $B$. 
    
    The set of strands in $B$ are $X(i,j)$ where $-1\le i< na$ and $nb\le j<(n+1)b$. The horizontal strands in the $nb$-th column, which is the first column in the rectangle $B$, are directly connected to the strands of $A$. Thus, we can use the strands of $A$, which are known, to determine the horizontal strands in the $nb$-th column. The translation maps $X(-1,2s_2+1)$ to $X(na-1,nb+2s_2+1)$ so we also know the colors of the vertical strands in the $na-1$-st row. We can see that we have all the strands we need to determine the rectangle $B$.  More formally, $Y(i,j)=X((na-1)-i,nb+j)$ for $-1\le i\le na$,$-1\le j< nb$. These are sufficient to determine $B$ by Lemma \ref{rectangledetermined}.  We can use similar reasoning  to show $C$ is determined. Therefore, we have determined the entire $(n+1)a \times (n+1)b$ rectangle and are done via induction.
    \end{proof}


In particular, this shows that if a carpet has an oblique translation, a finite number of strands are enough to determine it. We use this lemma in the proof of the following theorem.

\begin{theorem}\label{translationperiodic}
    If a carpet has an oblique translation, then it is a periodic carpet. 
\end{theorem}

\begin{proof}
    To simplify the proof we note that if a carpet has a translation of the form $X(i,j)=X(i+a,j+b)$ where $a$ and/or $b$ are odd, then it also has a translation by $(2a,2b)$ by applying the original translation twice. Because of this, proving that every carpet with a translation with $a$ and $b$ even is periodic is enough to show any carpet with a translation is periodic. So, from now on, we assume $a$ and $b$ are even.

    By Lemma \ref{translationfinitedetermines}, if $X$ has translation $X(i,j)=X(i+a,j+b)$, then there are finitely many fringe strands that determine the entire carpet. (In fact, the number of necessary fringe strands is $a + b$.) 
    
    Now, we define a series of carpets $Y_n$ given by  $Y_n(i,j)=X(i,j+nb)$. In other words, $Y_n$ is obtained from $X$ by dropping its first $nb$ columns. It follows that $Y_n$ inherits the same translation from $X$. More explicitly,  $Y_n(i,j)= X(i,j+nb) = X(i+a, j +nb + b) = Y_n(i+a, j+b)$. Hence, we can also apply Lemma \ref{translationfinitedetermines} to see $Y_n$ is determined by the $a + b$ fringe strands in its upper left corner.
    
    Since there are only a finite number of possibilities for each of these $a+b$ fringe strands, we only have finitely many possible $Y_n$'s. Hence, $Y_k=Y_m$ for some $k< m$. Choose $m$ to be the smallest such corresponding positive number.
    
    Suppose first that $k>0$, so $Y_{k-1}$ is defined. If we know the colors of $Y_k=Y_m$, then we can obtain the colors of a set of strands that determine $Y_{k-1}$ and $Y_{m-1}$, as follows.
    
    Consider $Y_{k-1}$. 
    By Lemma \ref{translationfinitedetermines},  strands determining $Y_{k-1}$ are the horizontal strands of the $(k(b-1)-1)$-th and $k(b-1)$-th  column in $X$ given by $(2s,k(b-1)-1)$ and $(2s+1,k(b-1))$, where $s<\frac{a}{2}$, and the vertical strands in the  the $-1$-st and $0$-th rows in $X$, given by  $(-1,k(b-1)+2r+1)$ and $(0,k(b-1)+2r)$  where $r<\frac{b}{2}$. Since $(a,b)$ translation is a symmetry of $Y_{k-1}$, these strands are sent to $(2s +a,kb-1)$ and $(2s+1 + a,kb)$, where $s<\frac{a}{2}$, and $(a,kb+2r)$ and $(a-1,kb+2r+1)$ where $r<\frac{b}{2}$. However, all of these strands are in $Y_k$ or determined by $Y_k.$ Hence, $Y_k$ determines $Y_{k-1}$.  
    

   Similarly,  $Y_{m-1}$ is determined by $Y_m$. Because $Y_{k}=Y_{m}$, the strands that determine $Y_{k-1}$ and $Y_{m-1}$ are labelled identically, and therefore $Y_{k-1} = Y_{m-1}$, thus contradicting the minimality of $m$. 
   
   So, it must be that $k=0$. But then $X = Y_0 = Y_m$, showing that $X$ has a horizontal translation of length $m$.  It follows that the top fringe of $X$ is periodic.
    
    Using the same argument vertically with $Z_n(i,j)=X(i+na,j)$, we see that the left fringe of $X$ is also periodic. Therefore, $X$ is periodic. 

\end{proof}

\medskip

\section{Periodicity of Rows and Columns}

\begin{figure}[htbp]
    \centering
    \includegraphics[height=3cm, width=0.8\linewidth]{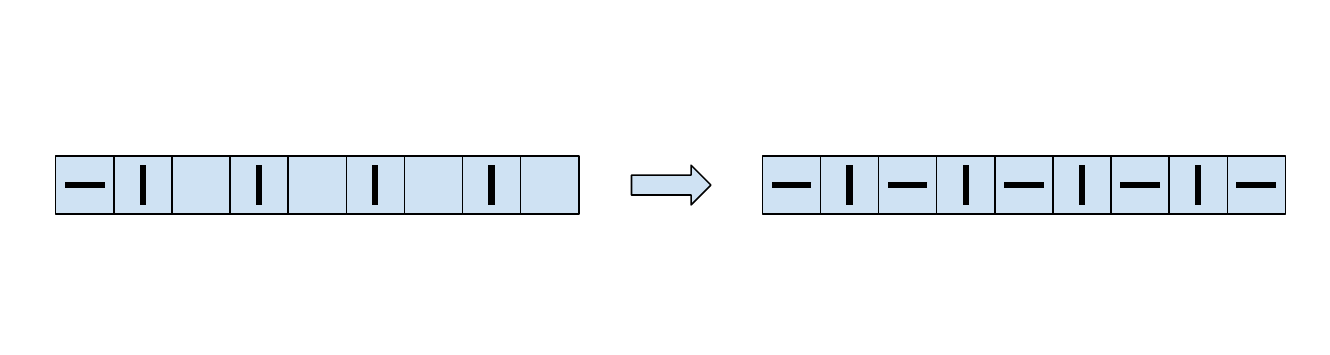}
    \caption{Tunneling under a series of strands.}
    \label{fig:tunnelingunder}
\end{figure}

Before our next lemma, we set the stage for a useful technique involving  one strand passing under a series of strands. By fixing a set of adjacent strands oriented in the same way, one can imagine taking a strand in from one end of the series and passing it underneath all the strands in series to the other side as in Figure \ref{fig:tunnelingunder}. That is what we mean by {\bf tunneling under} a series of strands.

\begin{figure}[htbp]
    \centering
    \includegraphics[height=8cm, width=0.95\linewidth]{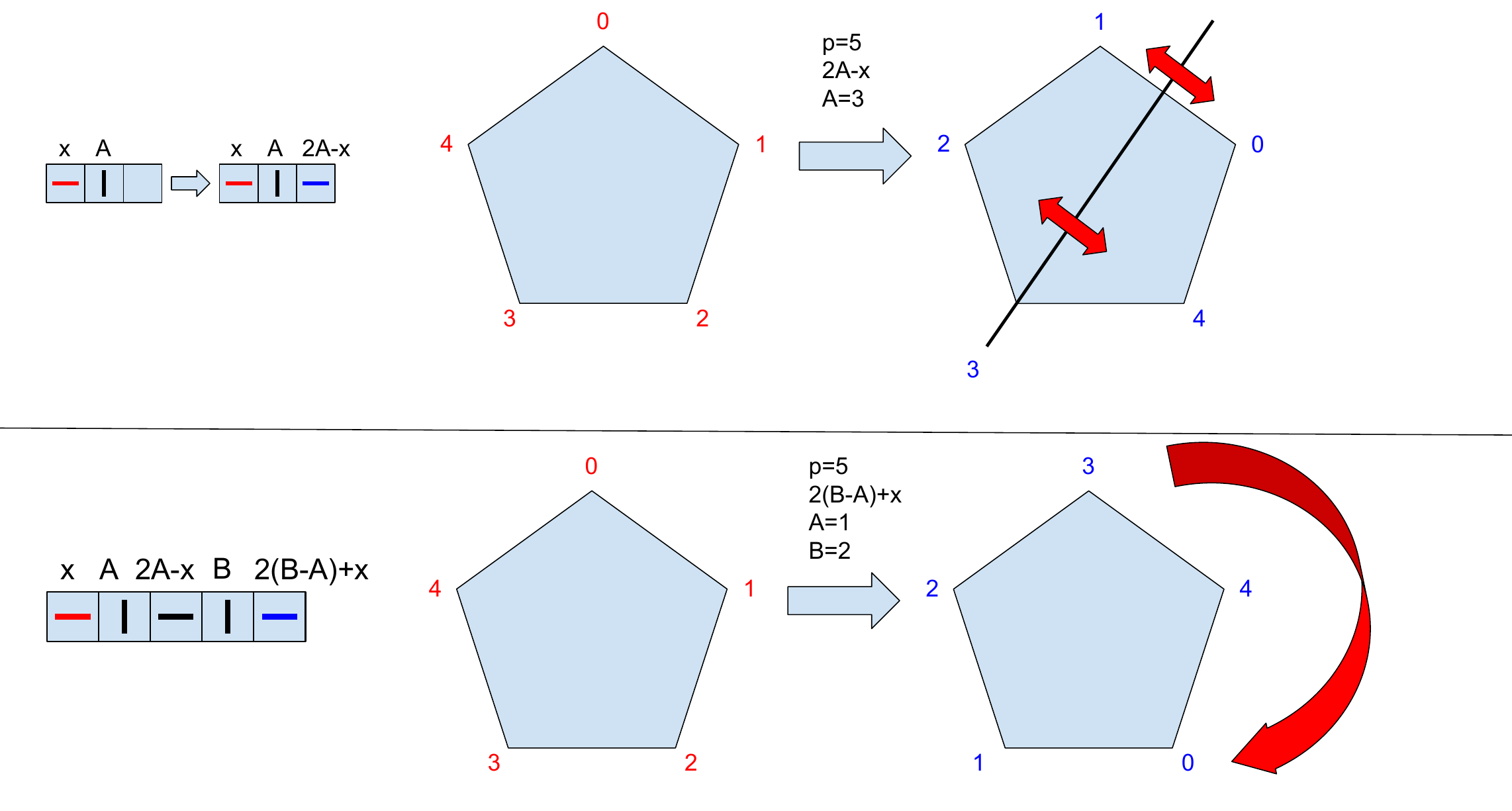}
    \caption{Tunneling under a one strand or under two strands act as maps from $\Z_5$ to $\Z_5$.}
    \label{fig:tunnelingyieldsgroups}
\end{figure}

In the image, if we fix the colors of the vertical strands, tunneling under a series of strands acts as a map from $\Z_q$ to $\Z_q$, for $q$ odd, where the color of the initial horizontal strand gets mapped to the color of the final horizontal strand, as illustrated in Figure
\ref{fig:tunnelingyieldsgroups},  which shows examples of tunneling under one strand and tunneling under two strands. 

As in the image, we  can see how the maps are dihedral permutations of elements in $\Z_5$, where a series of one strand generates a reflection and a series of two strands generates a rotation. More generally, the maps defined by a strand tunneling under a series of an odd number of strands is a reflection on $\Z_q$ and a strand tunneling under an even number of strands is a rotation on $\Z_q$.  This holds since a series with one strand generates a reflection. From there we use that fact that the product of two reflections generates a rotation and the product of a rotation with a reflection generates a reflection, finishing the proof.

This machinery allows us to prove the next theorem.

\begin{theorem}\label{periodicrowsandcolumns}
    If  $X$ is periodic, then all rows and columns of $X$ are periodic. 
\end{theorem}

\begin{proof}
    We show the rows are periodic. The argument for the columns is similar. We use induction on the rows. 
    
    We first show that the $0$-th row is periodic. If we restrict our attention to the subsequence of the fringe $\{X(0,2k)\}_{k\ge 0}$,  we know that because the fringe is periodic,  this subsequence is also periodic with some period $t$. 
    Taking the strand $X(0,-1)$ and tunneling under the fringes $X(0,2k)$ for $0\le k<t$ gives us $X(0,2t-1)$. We can then further tunnel under the fringe $X(0, 2k+t)$ for $t \le k < 2t$, which in labels is identical to the first set of strands we tunneled under.  This composes the two maps from $\Z_q$ to $\Z_q$ defined by the two identical length $t$ series. 
    If $t$ is odd, then the first map is a reflection and it has order two. Hence, the product is the identity. This implies that $X(0,-1)=X(0,4t-1)$ because applying the series map twice lands us at $(0,4t-1)$.
    
    If $t$ is even, then the first map is a rotation and so it has order at most $q$.  So, $X(0,-1)=X(0,2qt-1)$ since, applying the map $q$ times yields the identity. We can use the same logic to show $X(0,2k-1)=X(0,4t+2k-1)$ or $X(0,2k-1)=X(0,2qt+2k-1)$ depending on whether $t$ is odd or even. 
    Thus, the horizontal strands in the first row have period of either $2t$ or $qt$ and so the row has period $\text{lcm}(2t,t)=2t$ or $\text{lcm}(qt,t)=qt$. 


    So, both the 0-th row and the -1-st row are now periodic.
    Now, for the inductive step. Assume, we have proved that the $k-1$-st and $k$-th rows are periodic. We first show the vertical strands in the $k+1$-st row are periodic. Let the horizontal strands of row $k$ and the vertical strands of row $k-1$ have periods $p_h$ and $p_v$ respectively. Because of this, they both repeat at $\text{lcm}(p_v,p_h)$, meaning the vertical strands in $k+1$-st row which are determined by those two sets of strands repeat when they repeat and thus have a period of $\text{lcm}(p_v,p_h)$. The proof that the horizontal strands are periodic is the same proof as the base case. 
\end{proof}

\section{Diagonal Translation}

In this section, our goal is to prove the following. 

\begin{theorem}\label{translationdiagonal}
    A carpet $X$ in $\mathbb{V}_q$  has an oblique translation if and only if it has a diagonal translation.
\end{theorem}

In fact, in the process of proving this, we will also show that any carpet with an oblique translation also has a horizontal translation and a vertical translation. 

In order to prove this, we will find Lemma 7.4 of \cite{coloringcarpetsbook} useful. For completeness, we include its statement and proof here.

\begin{lemma} [Lemma 7.4 of \cite{coloringcarpetsbook}]\label{diagonalsdetermine}
Given a particular square in a $q$-colored carpet, it is determined by the colors along its main diagonal  and along either adjacent diagonal plus the color of one particular additional strand outside the square that extends the adjacent diagonal.
\end{lemma}

\begin{proof} We do the case that the square is a vertical square (that is, it's upper left strand is vertical), as in Figure \ref{fig:diagonalsdetermine}, with the colors of the main diagonal and the adjacent diagonal below the main diagonal determined. In the case of a horizontal square or in the case the adjacent diagonal is above the main diagonal, we make a different choice for the additional strand outside the square. (Note that the case of a vertical square with the adjacent diagonal above the main diagonal is obtained from Figure \ref{fig:diagonalsdetermine} by rotating by $180^\circ$.)

\begin{figure}[htpb]
    \centering
    \includegraphics[width=0.7\linewidth]{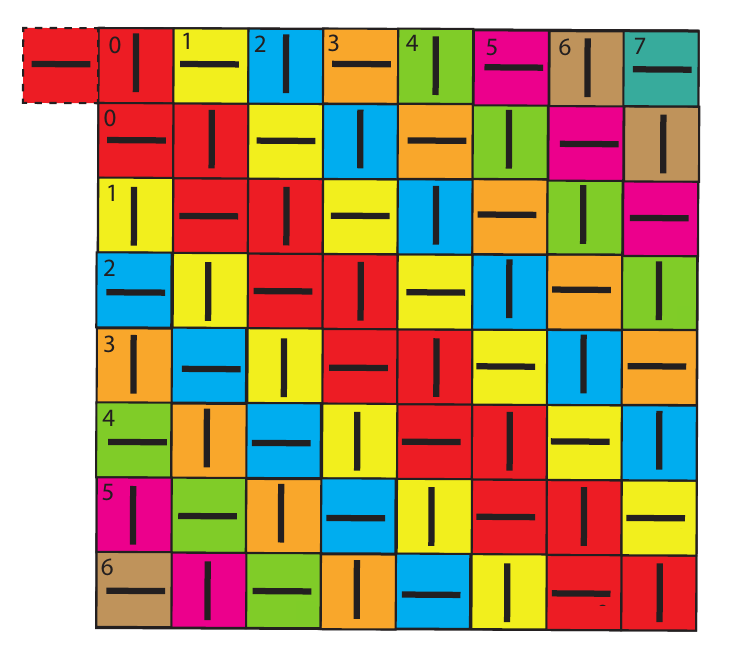}
    \caption{The labels on a diagonal and its adjacent diagonal extended by one determine all labels in the square.}
    \label{fig:diagonalsdetermine}
\end{figure}

We assume that the colors are known for the red tiles, extending the adjacent diagonal by one in the upper left. (Note: We do not mean by this diagram that all red tiles have the same label, only that all red tiles have been labelled.)  Then the labels corresponding to each subsequent color (see numbers at top and left to denote which tiles are next) are determined by the labels corresponding to the preceding colors. For instance, the labels for the yellow tiles in the lower adjacent diagonal are determined by the labels on the two red tiles directly above them. The labels on the yellow squares in the upper adjacent diagonal are determined by the labels on the two red tiles to their left. In this way,  the labels on the entire square of strands are determined.

\end{proof} 

We use this to prove a lemma analogous to Theorem 7.1 of \cite{coloringcarpetsbook}. 

\begin{lemma}\label{determiningstrands}
    For $n \in \mathbb{N} \setminus \{1\}$, let $X, Y \in \mathbb{V}_n$. Then, $X \subset Y$ if and only if there exist $r, s \in \mathbb{N}$ where $r + s$ is even such that 
    \begin{enumerate}[label=(\roman*)]
        \item $X(a,a) = Y(a+r, a+s)$ for all $a \in \mathbb{N}$,
        \item $X(a-1,a) = Y(a-1+r, a+s)$ for all $a \in \mathbb{N}$,
    \end{enumerate}
\end{lemma}

\begin{proof}
    From Lemma \ref{diagonalsdetermine}, we have that as $a$ grows, $X(a,a)$ and $X(a-1, a)$ determine larger and larger squares in $X$, each with its upper left corner in the upper left corner of the carpet. Hence, if $X(a,a)$ and $X(a-1, a)$ are known for all nonnegative integers $a$, all of $X$ is determined. But then that same set of strands with the same labels shifted by $(r,s)$ yields a copy of $X$ in $Y$, so $X \subset Y$.
\end{proof}

This can be further generalized to show that if a carpet $Y$ contains any determining set of another carpet $X$,  then $X$ is contained in $Y$.  But for our purposes, what we have proved is sufficient. Now for the proof of the theorem.

\begin{proof}[Proof of Theorem \ref{translationdiagonal}]
    The reverse direction is immediate since a diagonal translation  is an oblique translation.
Let $X$ be a carpet that has an oblique translation. By definition, there exist positive integers $a,b$ such that $X(i,j)=X(i+a,j+b)$ for all $i,j$. If $a=b$, then $X$ has a diagonal translation and we are done. Thus, we are left with two case, $a<b$ and $a>b$. Due to the similarity of the cases we will only prove the theorem for when $a<b$.
    
    By applying the translation $n$ times , where $n$ is any nonnegative integer, we see that $$X(n(b-a)+k,k)=X(n(b-a)+na+k,nb+k)=X(nb+k,nb+k)$$ and $$X(n(b-a)+k,k-1)=X(n(b-a)+na+k,nb+k-1)=X(nb+k,nb+k-1)$$for any nonnegative integer $k$. 
    
    We will use the above equations to translate all strands on the main diagonal and adjacent diagonal to its left to strands in the first $b$ columns. 
    We then utilize the periodicity of the columns to show the main diagonals are also eventually periodic. (See Figure \ref{fig:translatingdiagonal} for a depiction of the idea.)

     \begin{figure}[htbp]
    \centering
    \includegraphics[height=7cm, width=1\linewidth]{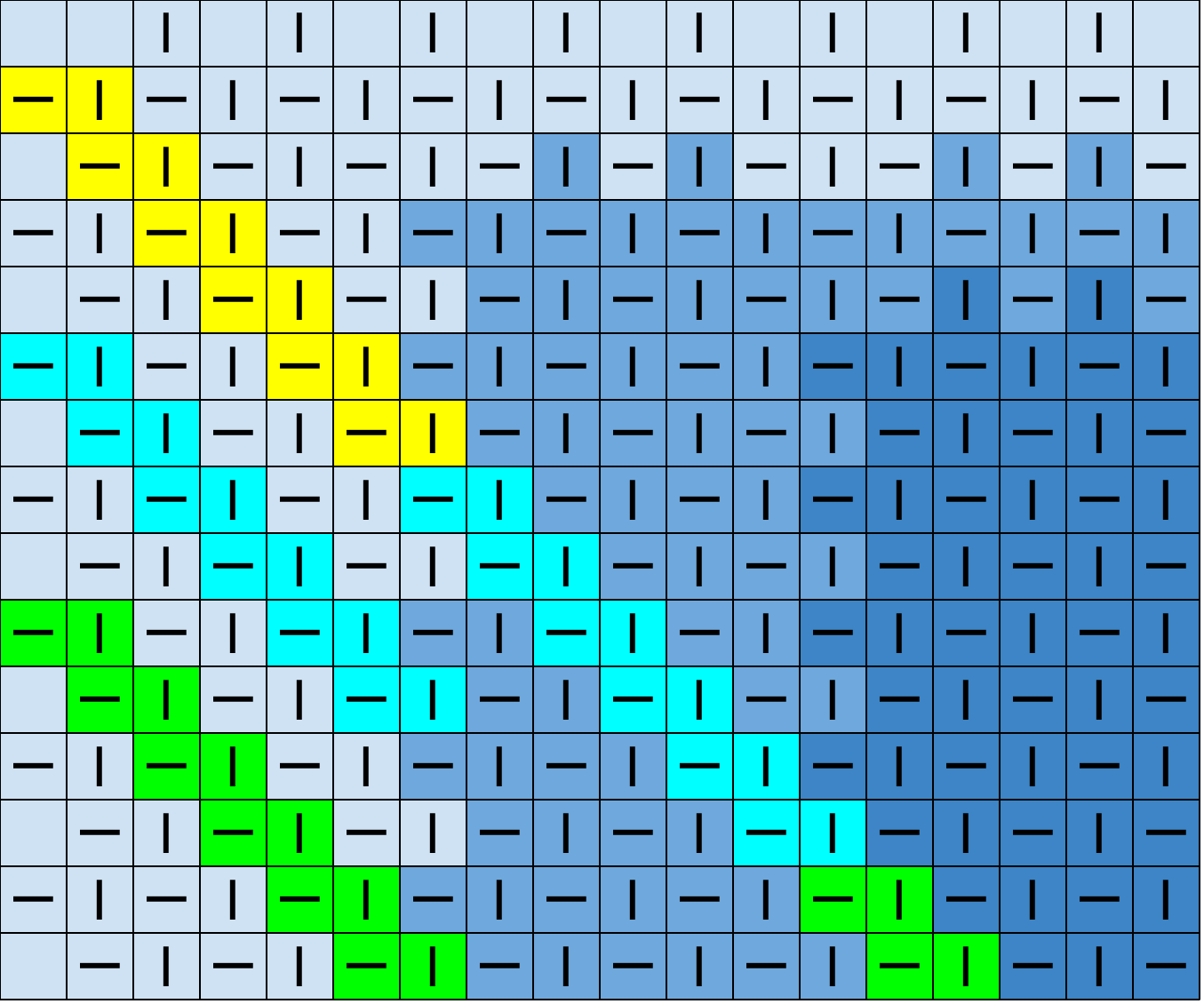}
    \caption{A visualization of how we are using the translation to translate the main diagonal and adjacent diagonal 
    to the first $b$ columns. The teal is translated to teal and the green is translated to the green.}
    \label{fig:translatingdiagonal}
\end{figure}
    
    Because $X$ is a periodic carpet, Theorem \ref{periodicrowsandcolumns} guarantees that each column is periodic. 
    It is actually simpler for us to view the vertical and horizontal strands in the $k$-th column as having separate periods, so let $v_k$ and $h_k$ be the periods for the vertical and horizontal strands respectively in the $k$-th column. 
    
    Let's first take a look at the horizontal strands in the adjacent diagonal. Using the above formula, $$X(n(b-a)+k,k-1)=X(nb+k,nb+k-1)\text{ where }n\in \Z_{\ge0}.$$  We can translate these horizontal strands  
     to strands in the first $b$ columns of horizontal strands by letting $-1\le k<b-1$. In the $k$-th column, the strands in $\{(n(b-a)+k,k-1)\}_{n\in\Z_{\ge0}}$ have period at most $h_k$ with respect to that set of strands which means the $n$-th element of the set will equal the $n+h_k$-th element. Thus, 
    \begin{align*}
        X(nb+k,nb+k-1)&=X(n(b-a)+k,k-1)
        \\ &=X((n+mh_k)(b-a)+k,k-1) \text{ for any }m\in \Z_{\ge0}
        \\ &= X((n+mh_k)b+k,(n+mh_k)b+k-1)
        \\ &= X(nb+k+mh_kb,nb+k-1+mh_kb).
    \end{align*}
    This equality shows that the $(nb+k)$-th horizontal strand in the adjacent diagonal repeats every $h_kb$ strands. It is also true that these strands repeat on every multiple of $h_kb$ strands. If we take $p_h=b \cdot \text{lcm}(h_{-1},h_0,...,h_{b-2})$ which is a multiple of $h_k$ for each $k$, it follows that the $(nb+k)$-th horizontal strand in the adjacent diagonal repeats every $p_h$ strands, for all $n$ and $k$. This is all the horizontal strands. 

    Similarly, we can translate vertical strands on the main diagonal to strands in the first $b$ columns of vertical strands by letting $0\le k<b$. The difference between the cases is due to the fact that there are no vertical strands in the $-1$-th column. Moreover, in the horizontal case, the horizontal strands in the adjacent diagonal can be translated to the $b-1$-th column, whereas in the vertical case they can only be translated to the $b$-th column. Similar to the previous case, in the $k$-th column, the strands in $\{(n(b-a)+k,k)\}_{n\in\Z_{\ge0}}$ have a period of at most $v_k$ with respect to that set and it follows that  
    \begin{align*}
        X(nb+k,nb+k)&=X(n(b-a)+k,k)
        \\ &=X((n+mv_k)(b-a)+k,k) \text{ for any }m\in \Z_{\ge0}
        \\ &= X((n+mv_k)b+k,(n+mv_k)b+k)
        \\ &= X(nb+k+mv_kb,nb+k+mv_kb).
    \end{align*}
    This equality is showing that the $(nb+k)$-th vertical strand in the main diagonal repeats every $v_kb$ strands. If we now take $p_v=b \cdot \text{lcm}(h_{-1},h_0,...,h_{b-2})$, it follows that the $(nb+k)$-th vertical strand in the main diagonal repeats every $p_v$ strands, for all $n$ and $k$. This is all the vertical strands.

    By taking the least common multiple of $p_h$ and $p_v$, $p=\text{lcm}(p_h,p_v)$, we obtain a period that works for both the vertical strands in the main diagonal and the horizontal strands in the adjacent diagonal to its left, which is an upper bound for the minimal period for those two. By using Lemma \ref{determiningstrands} with $X=Y$ and $r=s=p$, we see that $X(i,j)=X(i+p,j+p)$, which completes the proof.

    \end{proof}

    \section{Vertical and Horizontal Translations}

    Now that we have dealt with oblique translations, it remains to consider what happens when we have either a horizontal translation or a vertical translation. These will not induce a diagonal translation but in some sense they almost do.

    \begin{theorem}Let $X$ be a $q$-colored carpet for $q$ odd, with a horizontal (vertical) translation. Then a finite number of rows (columns) can be removed from the top (left) to obtain a carpet $Y \subset X$ such that $Y$ has a diagonal translation.
    \end{theorem}

    \begin{proof} We focus on the case of a horizontal translation. The argument for a vertical translation is essentially the same. The horizontal translation must be of even length so that it sends vertical strands to vertical strands, so let the length of the horizontal translation be $2k$. Then in any given row, there are $k$ vertical strands before the labels repeat. Let $v_1, v_2, \dots v_k$ denote the labels on these vertical strands.
       We separate the cases when $k$ is odd and $k$ is even.

       When $k$ is odd, then for any given row, in order that the row have period at most $2k$, it must be that the fringe label for that row, call it $r$, is sent to itself after tunneling under the $k$ vertical strands. But as we have seen, with $k$ an odd number, and $q$ odd, the tunneling map corresponds to a reflection. Hence, there is a unique $r$ corresponding to the row that will yield the requisite period. We can calculate that tunneling map sends send $r$ to $-2v_1 + 2v_2 - 2v_3 +  \dots + v_k -r$. So, to make that equal to $r$, it  must be that $r = v_1 -v_2+ v_3- \dots -v_k \pmod q$.

       Thus, once we pick the $2k$ labels for the fringe at the top of the carpet (which in turn determine all the labels for the top fringe by repeated translation), the left fringe is completely determined.

       However, when we consider the beginning $k$ vertical strands in pairs of adjacent rows, with the first crossing of the top row corresponding to a vertical overstrand, there are only a finite number of options to assign elements from $Z_q$ to them. Since these labels determine the two left fringes of the pair of rows, there are only a finite number of options these $2k$ labels.  Hence, by the Pigeon Hole Principle, there will be a subsequent pair of rows that have identical vertical strand labels to an earlier pair of rows. Because each left fringe is already determined by the row it is in, this means that the sequence of rows between the first occurrence of the pair and the second occurrence of the pair will repeat ad infinitum. Hence, if we drop all rows in $X$ before the first occurrence of the pair, the resulting carpet $Y$ will possess both a vertical and a horizontal translation, and therefore an oblique translation. Hence, $Y$ will have a diagonal translation.

       When $k$ is even, the tunneling map yields a rotation given by$ T(r) = 2(-v_1 + v_2 - v_3 + \dots +v_k) + r$. Hence, in order to make sure the result is $r$ so we obtain the desired period, we need the resulting rotation to be trivial. This forces

       $$v_1 - v_2 + v_3 -\dots +v_k \equiv 0 \pmod q.$$

       So, we choose the top fringe to make the vertical strands in the 0th and first rows satisfy this condition. However, then to make sure that the next row also satisfies this condition, we need $2r = (k-1) v_1 + (k-2) v_2 + \dots +1 v_{k-1} + 0 v_k \pmod q$. Hence, all subsequent fringe labels on the left are determined by the choices we made for the $2k$ fringe labels at the top. However, once all these fringe elements are determined, exactly as we argued in the previous case, there must be a pair of adjacent rows with labels that is eventually repeated, and this again forces the carpet below the first pair of such rows to have a vertical translation, as we wanted to show.
    \end{proof}

    \bibliographystyle{plain}
\bibliography{references}

\end{document}